\documentclass[11pt]{amsart}
\usepackage[T1]{fontenc}
\usepackage{newtxtext,newtxmath,microtype}
\usepackage{enumitem}
\usepackage{xcolor}
\usepackage{hyperref}
\definecolor{links}{RGB}{11,83,95}
\hypersetup{colorlinks=true,linkcolor=links,urlcolor=links,citecolor=links,
 pdftitle={A note on degree estimates for proper holomorphic maps between balls},
 pdfsubject={Proper holomorphic maps between unit balls}}

\newtheorem{theorem}{Theorem}
\newcommand{\B}{\mathbb B}
\newcommand{\C}{\mathbb C}
\newcommand{\norm}[1]{\lVert #1\rVert}
\begin{document}

\title[Degree Estimates]{A Note on Degree Estimates for Proper Holomorphic Maps Between Balls}
\author[Grundmeier]{Dusty Grundmeier}
\address{Department of Mathematics, The Ohio State University, Columbus, OH 43210} 
\email{grundmeier.1@osu.edu} 

\begin{abstract}
We give explicit proper polynomial maps
$\B^3\to\B^{11}$ of degree six and $\B^2\to\B^{13}$ of degree $24$.
In each case the degree exceeds the sharp bound for monomial maps
by one. Both examples belong to a family of proper polynomial maps
depending on two integer parameters. For maps $\B^2\to\B^N$ the
family reaches degree
$3N-15$ for every $N\ge13$, and degree of order $N^{3/2}$ along a
subsequence. Thus no linear bound in $N$ holds for $n=2$.
\end{abstract}

\maketitle

\section{Introduction}

Let \(\mathbb B^n\) be the open unit ball in \(\mathbb C^n\). Forstneri\v{c} \cite{Fo} showed that for \(2\le n\le N\), the degree \(d\) of a proper rational map \(f\colon\mathbb B^n\to\mathbb B^N\) is bounded in terms of \(n\) and \(N\) alone. It is natural to ask for the best possible bound.

For monomial maps the sharp bounds are
\[
 d\le 2N-3\quad\text{if }n=2,\qquad
 d\le\frac{N-1}{n-1}\quad\text{if }n\ge3.
\]
D'Angelo, Kos, and Riehl \cite{DKR} proved the first estimate.
Brooks and Grundmeier \cite{BG} later gave another proof using
commutative algebra. Lebl and Peters proved the second estimate
for $n=3$ in \cite{LP1} and for $n\ge4$ in \cite{LP2}. It has been conjectured that these bounds hold for all proper rational
maps between balls (see \cite{D,DLP,D21}). D'Angelo lists finding the best bound as an open problem in the book \cite{D21}.

For proper rational maps with $n=2$, the conjectured bound follows
from Faran's classification \cite{Fa} when $N=3$ and was proved by Hu,
Shi, and Yuan \cite[Theorem~1.1]{HSY} when $N=4$. For $n\ge3$,
Huang, Ji, and Xu \cite[Corollary~1.3]{HJX} proved the conjectured
estimate for maps of geometric rank one.

We show that both estimates fail even for polynomial maps.

\begin{theorem}\label{main}
There are proper polynomial maps with linearly independent components
as follows.
\begin{enumerate}[label=\textup{(\alph*)},leftmargin=2.2em]
\item A map $\B^3\to\B^{11}$ of degree $6$; the conjectured bound is $5$.
\item A map $\B^2\to\B^{13}$ of degree $24$; the conjectured bound is $23$.
\item For every $N\ge13$, a map $\B^2\to\B^N$ of degree $3N-15$.
 For $N=3k^2+1$ with $k\ge2$, a map $\B^2\to\B^N$ of degree
 $2k^2(k+1)>\frac{2}{3\sqrt3}(N-1)^{3/2}$.
\end{enumerate}
\end{theorem}

For $n=2$, Meylan \cite{M} proved that $d\le N(N-1)/2$.
D'Angelo and Lebl \cite{DL} used this result to obtain
\[
 d\le \frac{N(N-1)}{2(2n-3)}\qquad(n\ge2).
\]
Together, Theorem~\ref{main}\textup{(c)} and Meylan's estimate show
that the largest possible degree of a proper rational map
$\B^2\to\B^N$ grows at least like $N^{3/2}$ and at most like $N^2$.

The examples combine components using
successive applications of D'Angelo's partial tensor product operation,
which generalizes a classical construction of Whitney.
We illustrate this in three variables in
Section~\ref{sec:idea} and carry out the general construction in
Section~\ref{sec:family}.

{\bf Statement of AI Use.} OpenAI's ChatGPT Astra 6.2 found the maps in this paper. It also helped to revise this manuscript. The author independently checked the proofs and calculations in this paper. 

\section{Explicit examples}\label{sec:examples}

\subsection{Three variables}
Put $a=1/\sqrt3$ and $b=\sqrt{2/3}$, and let
\begin{equation}\label{example}
 F(x,y,z)=
 \begin{pmatrix}
 x^2y^2z^2\\[2pt]
 a(x^2z^2+2xy^3z^2)\\
 a(x^2+2xy^2z^3)\\
 a(y^4z^2+2xyz^2)\\
 a(y^2+2yz^3)\\
 a(y^2z^4+2xz)\\
 a(z^4+2yz)\\
 b(xy+xz^3+y^3z^3)\\[2pt]
 b(xz^2-y^3z^2)\\
 b(x-y^2z^3)\\
 b(y-z^3)
 \end{pmatrix}.
\end{equation}

\begin{proof}[Proof of Theorem~\ref{main}\textup{(a)}]
The first component of $F$ has degree six, and no component has higher
degree. No monomial occurs in more than one component, so the
components are linearly independent. Set
\[
 \rho=|x|^2+|y|^2+|z|^2,\qquad
 R=1+|z|^4+|yz|^4,\qquad
 M=\big|\bar x\,y^2z^2+\bar y\,z^2+\bar z\big|^2.
\]
Expanding the squares gives
\[
 \sum_{j=1}^{8}|F_j|^2=\frac{\rho^2R+2\rho M}{3}-(R-1),
 \qquad
 \sum_{j=9}^{11}|F_j|^2=\frac{2}{3}(\rho R-M),
\]
and therefore
\[
 1-\norm{F}^2=\frac{1-\rho}{3}\big((3+\rho)R+2M\big).
\]
Since $R\ge1$ and $M\ge0$, the right side is positive for $\rho<1$ and
zero for $\rho=1$. So $F$ maps $\B^3$ into $\B^{11}$ and the unit sphere
into the unit sphere, and $F$ is proper.
\end{proof}

\subsection{Two variables}
For $(z,w)\in\C^2$ put
\[
 r=w^8,\qquad p=\frac{8zw^7+\sqrt2\,w^{16}}{\sqrt{10}},\qquad
 A=\frac{zr}{\sqrt2}-wp,\qquad B=z-\frac{wr}{\sqrt2},
\]
and define eleven polynomials $C_0,\dots,C_{10}$ by
\begin{equation}\label{binary-coeff}
 (zu+wv)^8\bigl(pu^2+\sqrt2\,r\,uv+v^2\bigr)
 =\sum_{j=0}^{10}\sqrt{\tbinom{10}{j}}\,C_j\,u^{10-j}v^j.
\end{equation}
Here $u,v$ are auxiliary variables. Tensoring $(p,r,1)$ with the
degree-eight Veronese map gives $27$ components. Collecting like
powers of $u,v$ combines these into the eleven normalized
coefficients $C_j$. The last two are $C_{10}=w^8=r$
and $C_9=(8zw^7+\sqrt2\,w^8r)/\sqrt{10}=p$. Omitting them, let
\begin{equation}\label{binary-map}
 G=\Bigl(C_0,\dots,C_8,\
 \sqrt{\tfrac85}\,zA,\
 \sqrt{\tfrac45}\,(zB+wA),\
 \sqrt{\tfrac85}\,wB,\
 \sqrt{\tfrac8{45}}\,(zB-wA)\Bigr).
\end{equation}
The last four components of $G$ restore the squared norm lost in
grouping the products on the unit sphere.

For $0\le j\le8$ we have
\[
 \sqrt{\tbinom{10}{j}}\;C_j
 =\tbinom8{j-2}z^{10-j}w^{j-2}
 +\Bigl(\tfrac{8}{\sqrt{10}}\tbinom8j+\sqrt2\tbinom8{j-1}\Bigr)z^{9-j}w^{j+7}
 +\tfrac1{\sqrt5}\tbinom8j z^{8-j}w^{j+16},
\]
where $\binom8i=0$ for $i<0$ and the first summand is omitted for $j<2$.
Also,
\[
 A=\frac{\sqrt5-8}{\sqrt{10}}\,zw^8-\frac{w^{17}}{\sqrt5},\qquad
 B=z-\frac{w^9}{\sqrt2}.
\]
So each of the thirteen components of $G$ has at most three terms.

\begin{proof}[Proof of Theorem~\ref{main}\textup{(b)}]
Fix $|z|^2+|w|^2=1$. We use the inner product for which the monomials
$\sqrt{\binom sj}\,u^{s-j}v^j$, $0\le j\le s$, are
orthonormal. They remain orthonormal upon replacing
$u,v$ by
\[
 L=zu+wv,\qquad D=-\bar w u+\bar z v,
\]
respectively. Comparing coefficients in
$(|L|^2+|D|^2)^s=(|u|^2+|v|^2)^s$ shows that the change of basis is unitary.

Write the quadratic factor in \eqref{binary-coeff} as
\[
 P=pu^2+\sqrt2\,r\,uv+v^2=\alpha L^2+\sqrt2\,\beta LD+\gamma D^2,
\]
so that $|\alpha|^2+|\beta|^2+|\gamma|^2=\norm P^2=|p|^2+|r|^2+1$.
Multiplying by $L^8$ and taking the squared norm gives
\[
 \sum_{j=0}^{10}|C_j|^2
 =|\alpha|^2+\tfrac15|\beta|^2+\tfrac1{45}|\gamma|^2.
\]
A direct calculation gives
\[
 Au+Bv=\tfrac{\beta}{\sqrt2}\,L+\gamma D,\qquad zB-wA=\gamma.
\]
Computing the squared norm of $L(Au+Bv)$ in the variables $u,v$
and in the variables $L,D$ gives
\[
 |zA|^2+\tfrac12|zB+wA|^2+|wB|^2
 =\tfrac12\bigl(|\beta|^2+|\gamma|^2\bigr).
\]
The last four entries of $G$ therefore contribute
$\tfrac45(|\beta|^2+|\gamma|^2)+\tfrac8{45}|\gamma|^2$, and adding the
sum over all eleven $C_j$ gives $|\alpha|^2+|\beta|^2+|\gamma|^2$.
Since $C_9=p$ and $C_{10}=r$, the corresponding terms cancel,
leaving $\norm G^2=1$ on the sphere. Since $G(0)=0$, the maximum
principle gives properness.

For $0\le j\le8$ the term of highest degree in $C_j$ is a nonzero
multiple of $z^{8-j}w^{16+j}$, of degree $24$. An invertible linear
change of the last four entries gives $zA,wA,zB,wB$. Their terms of
highest degree are multiples of $zw^{17},w^{18},zw^9,w^{10}$,
respectively. These thirteen monomials are
distinct, so the components are linearly independent and $\deg G=24$.
\end{proof}

\section{Tensoring and grouping components}\label{sec:idea}

Write $X=(x,y,z)$. We use D'Angelo's tensor product construction
\cite{D88} as described by D'Angelo and Lebl \cite[\S5]{DLW}.
Tensoring a single component $f$ with the identity map replaces
$f$ by $(xf,yf,zf)$. Since
$|xf|^2+|yf|^2+|zf|^2=\norm X^2|f|^2$, this preserves the squared
norm on the unit sphere. Starting with the constant $1$, we tensor
a component of highest degree with the identity map at each step.
Each such tensoring increases the degree by one and the number of
components by two. After six steps we obtain a proper map of degree
six with thirteen components, attaining equality in the conjectured
bound.

Now replace $f$ by $fV(X)$, where $V$ is the quadratic Veronese map
\[
 V(X)=\big(x^2,\,y^2,\,z^2,\,\sqrt2\,xy,\,\sqrt2\,xz,\,\sqrt2\,yz\big).
\]
Since $\norm{V(X)}^2=\norm X^4$, this also preserves the squared norm
on the sphere. Three successive tensorings with $V$ give a proper map
of degree six with $1+3\cdot5=16$ components. We show how to reduce
the number of components to eleven.

\subsection*{Grouping the products}

Let $r=1$. We tensor $r$ with $V$, then a component $q$
of $rV$ with $V$, and finally a component $p$ of $qV$
with $V$. Thus the resulting map is obtained from
\[
 (pV,qV,rV)
\]
by deleting the component $q$ from $rV$ and the component
$p$ from $qV$.

For the moment, let $P=(p,q,r)$ be arbitrary. On the unit
sphere we have
\[
 \norm{(pV,qV,rV)}^2=\norm P^2.
\]
When $P=X$, the eighteen components of $(pV,qV,rV)$
are constant multiples of the ten cubic monomials in
$x,y,z$. This suggests a grouping of the components
for arbitrary $P$.

For instance, the group of $x^2y$ consists of $x^2q$ and $\sqrt2\,xyp$,
and
\[
 |x^2q|^2+2|xyp|^2
    =\tfrac13|x^2q+2xyp|^2+\tfrac23|x|^2|xq-yp|^2.
\]
The group of $xy^2$ gives the same minor $xq-yp$, now with the factor
$\tfrac23|y|^2$. The missing $\tfrac23|z|^2$ comes from the group of
$xyz$. With $A=xyr$, $B=xzq$ and $C=yzp$, its three entries give
\[
 2\big(|A|^2+|B|^2+|C|^2\big)
  =\tfrac23|A+B+C|^2
    +\tfrac23\big(|A-B|^2+|B-C|^2+|C-A|^2\big).
\]
Since $B-C=z(xq-yp)$, the three remainders containing this minor add up
to
\[
 \tfrac23\big(|x|^2+|y|^2+|z|^2\big)|xq-yp|^2
                  =\tfrac23|xq-yp|^2\qquad\text{on the sphere}.
\]
The other two minors behave in the same way. On the sphere a single
coordinate now accounts for all three contributions of each minor.

Let $T(X,P)$ be the vector of ten coefficients obtained by grouping
the terms of
\[
 (xu+yv+zw)^2\,(pu+qv+rw)
\]
according to the monomials in $u,v,w$ and dividing each coefficient by
the square root of the corresponding multinomial coefficient. On the sphere,
\begin{equation}\label{whitney}
 \norm{T(X,P)}^2+
 \tfrac23\big(|xq-yp|^2+|xr-zp|^2+|yr-zq|^2\big)=\norm P^2.
\end{equation}

\subsection*{Choosing the coefficients}
The coefficients of $u^3,v^3,w^3$ are $x^2p,y^2q,z^2r$, respectively.
Each comes from a single term, so the grouping leaves them unchanged.
We may therefore take
\[
 r=1,\qquad q=z^2r=z^2,\qquad p=y^2q=y^2z^2.
\]
With this choice, $|z^2r|^2=|q|^2$ and $|y^2q|^2=|p|^2$ occur on
both sides of \eqref{whitney}. Canceling these terms leaves a sum
of $10+3-2=11$ squared moduli equal to $1$ on the unit sphere.
The corresponding components are precisely those of \eqref{example}.

\section{A general family}\label{sec:family}

We generalize the identity \eqref{whitney} by replacing
\[
 (xu+yv+zw)^2(pu+qv+rw)
\]
with the product of the $m$-th power of a linear form and a
homogeneous polynomial of degree $k$ in $n$ variables. As in the
preceding section, we choose the coefficients of this polynomial
recursively so that all but one of the squares on the right side
of the resulting identity cancel.

Write $c_s=\binom{n+s-1}{s}$ for the number of monomials of degree $s$
in $n$ variables.

\begin{theorem}\label{family}
Let $n\ge2$ and $m>k\ge1$ be integers, and put $K=c_k$. There is a
proper polynomial map $F\colon\B^n\to\B^N$ with $F(0)=0$ and linearly
independent components, where
\begin{equation}\label{counts}
 d=\deg F=mK,\qquad N=c_{m+k}+K^2-c_{2k}-K+1.
\end{equation}
\end{theorem}

For $m=2$ and $k=1$ this gives the map \eqref{example} when $n=3$, and
a degree-eight map $\B^4\to\B^{23}$ when $n=4$, where the conjectured
bound is $22/3$.

When $n=2$, taking $k=1$ gives $d=2N-4$.
Taking $k=2$ gives $d-(2N-3)=m-7$, so the first
value of $m$ for which the conjectured bound fails
is $m=8$, giving the map \eqref{binary-map}.

\begin{proof}[Proof of Theorem~\ref{main}\textup{(c)}]
For $n=2$ the formulas \eqref{counts} become $d=m(k+1)$ and
$N=m+k^2+1$. Taking $k=2$ and $m=N-5$ gives $d=3N-15$ for every
$N\ge13$. Taking $m=2k^2$ gives $N=3k^2+1$ and
$d=2k^2(k+1)>2k^3=\frac{2}{3\sqrt3}(N-1)^{3/2}$.
\end{proof}

\begin{proof}[Proof of Theorem~\ref{family}]
Write $X=(x_1,\dots,x_n)$ and $u=(u_1,\dots,u_n)$. For $|\alpha|=s$
let $\binom s\alpha=s!/(\alpha_1!\cdots\alpha_n!)$.

\medskip\noindent\textit{A sum of squares.}
For $P=(p_\alpha)_{|\alpha|=k}\in\C^K$, define $T(X,P)=(T_\delta)_{|\delta|=m+k}$
by
\begin{equation}\label{mult}
 \Big(\sum_{i=1}^n x_i u_i\Big)^m
 \sum_{|\alpha|=k}\sqrt{\tbinom k\alpha}\,p_\alpha u^\alpha
 =
 \sum_{|\delta|=m+k}\sqrt{\tbinom{m+k}\delta}\,T_\delta u^\delta.
\end{equation}
We show that there are $K^2-c_{2k}$ linearly independent polynomials
$Q_\ell(X,P)$, homogeneous of degree $k$ in $X$ and linear in $P$, such
that for $\norm X=1$
\begin{equation}\label{identity}
 \norm{T(X,P)}^2+\sum_\ell|Q_\ell(X,P)|^2=\norm P^2.
\end{equation}
For $n=2$, $m=8$ and $k=2$, write
$X=(z,w)$ and $(p_{(0,2)},p_{(1,1)},p_{(2,0)})=(q,r,p)$.
Then $T_{(10-j,j)}$ is $C_j$ in \eqref{binary-coeff} with $v^2$
replaced by $qv^2$. We may take the $Q_\ell$ to be the last four
entries of \eqref{binary-map} with $B=zq-wr/\sqrt2$.

For $Y=(y_1,\dots,y_n)\in\C^n$ let
$V_s(Y)=(\sqrt{\tbinom{s}{\alpha}}\,Y^\alpha)_{|\alpha|=s}$.
We first take $P=V_k(Y)$, so that the second factor in
\eqref{mult} is $(y_1u_1+\cdots+y_nu_n)^k$. The coefficient of $t^k$
in $V_{m+k}(X+tY)$ is then $\binom{m+k}k T(X,V_k(Y))$.

Fix $\norm X=1$ and put
\[
 a=\norm X^2\norm Y^2,\qquad b=|\langle X,Y\rangle|^2.
\]
Comparing coefficients of $t^k\bar t^k$ in
\[
 \norm{V_{m+k}(X+tY)}^2=\norm{X+tY}^{2(m+k)}
\]
gives
\[
 \norm{T(X,V_k(Y))}^2
 =\sum_{j=0}^k\lambda_j a^{k-j}b^j,\qquad
 \lambda_j=\frac{\binom mj\binom kj}{\binom{m+k}k}.
\]
Here $j$ counts how often each of the two cross terms in
$\norm{X+tY}^2$ occurs in the expansion. Taking $Y=X$ gives
$\sum_j\lambda_j=1$. Since $\norm{V_k(Y)}^2=a^k$, we obtain
\[
 \norm{V_k(Y)}^2-\norm{T(X,V_k(Y))}^2
 =\sum_{j=1}^k\lambda_j a^{k-j}(a^j-b^j).
\]

By the multinomial theorem, $\langle V_j(X),V_j(Y)\rangle
=\langle X,Y\rangle^j$. Thus Lagrange's identity gives
\[
 a^j-b^j
 =\sum_{\substack{|\alpha|=|\beta|=j\\ \alpha<\beta}}
 \binom j\alpha\binom j\beta
 |X^\alpha Y^\beta-X^\beta Y^\alpha|^2,
\]
where we use lexicographic order. For $m=2$ and $k=1$ the difference
of squared norms is just $\tfrac23(a-b)$. Taking $X=(x,y,z)$ and
$Y=(p,q,r)$ gives \eqref{whitney}. In particular, $\tfrac23|xq-yp|^2$
is the term we obtained from the groups of $x^2y$, $xy^2$ and $xyz$
in Section~\ref{sec:idea}.

To count the independent squares, group the $K^2$ monomials
$X^\mu Y^\nu$, $|\mu|=|\nu|=k$, according to $\mu+\nu$.
Expanding $a^{k-j}$ gives a sum of terms $c|M_1-M_2|^2$, where $c>0$
and $M_1,M_2$ are monomials in the same group. Every pair of distinct
monomials in a group occurs. To see this, factor out the greatest
common monomial from $M_1-M_2$. The remaining terms have the same
combined exponents and no common factor, so their difference is
$X^\alpha Y^\beta-X^\beta Y^\alpha$ with
$|\alpha|=|\beta|=j$ for some $1\le j\le k$. The common factor has
degree $k-j$ in each of $X$ and $Y$, and $\lambda_j>0$.

There are $c_{2k}$ groups, one for each monomial of degree $2k$.
Within a group of $r$ monomials the differences span a space of
dimension $r-1$, as we see by subtracting a fixed monomial from
each of the others. Different groups have no monomials in common.
Thus our sum of squares, viewed as a Hermitian form in the $K^2$
monomials, has rank $K^2-c_{2k}$.
Diagonalizing it gives a sum of squared moduli of $K^2-c_{2k}$
linearly independent polynomials of degree $k$ in each of $X$ and $Y$.

Finally, replace each $\sqrt{\tbinom{k}{\alpha}}\,Y^\alpha$ by
$p_\alpha$ in the polynomials inside the squared norms. This preserves
linear independence and gives \eqref{identity} for arbitrary $P$,
since the monomials $Y^\alpha\overline{Y^\beta}$ are linearly
independent.

\medskip\noindent\textit{Choosing the coefficients.}
Order the multiindices $\alpha$ with $|\alpha|=k$ lexicographically, from
$ke_n$ to $ke_1$. Write $p_1,\dots,p_K$ for the coefficients $p_\alpha$
in this order. For each $\alpha$, let $i$ be the last position with
$\alpha_i>0$ and select the coefficient
\[
 T_{\alpha+me_i}.
\]
Denote the selected coefficients, in the same order, by $t_1,\dots,t_K$.
Their indices are distinct, since $i$ is the only position of
$\alpha+me_i$ with an entry greater than $k$. Define
\begin{equation}\label{rec}
 p_1=1,\qquad p_{j+1}=t_j\quad(1\le j<K).
\end{equation}
For $n=3$, $m=2$ and $k=1$, we have $(p_1,p_2,p_3)=(r,q,p)$ and
$(t_1,t_2,t_3)=(z^2r,y^2q,x^2p)$, as in Section~\ref{sec:idea}.
For $n=2$, $m=8$ and $k=2$, we obtain $p_1=1$, $p_2=C_{10}=r$ and
$p_3=C_9=p$, as in Section~\ref{sec:examples}.

To see that \eqref{rec} is well defined, suppose $p_j$ corresponds to
$\alpha$, so that $t_j=T_{\alpha+me_i}$. By \eqref{mult}, $p_\beta$
contributes to $t_j$ only if $\beta\le\alpha+me_i$ coordinatewise.
Then $\beta_a=0$ for $a>i$ and $\beta_a\le\alpha_a$ for $a<i$.
Since $|\beta|=|\alpha|$, either $\beta=\alpha$ or $\beta$ precedes
$\alpha$. Thus $t_j$ involves only $p_1,\dots,p_j$, and the contribution
of $p_j$ is a nonzero multiple of $x_i^m p_j$. By induction,
$\deg p_j=(j-1)m$, and all terms of $p_j$ have degree divisible by $m$.

In \eqref{identity}, the squares $|t_1|^2,\dots,|t_{K-1}|^2$ cancel
$|p_2|^2,\dots,|p_K|^2$, leaving $|p_1|^2=1$ on the right. Let $F$
consist of the remaining $T_\delta$ and the $Q_\ell$. Then $\norm F=1$
on the sphere and $F(0)=0$. The maximum principle gives
$F(\B^n)\subset\B^N$, and the boundary identity gives properness.
Every $T_\delta$ has degree at most $m+(K-1)m=mK$, every $Q_\ell$
has degree at most $k+(K-1)m<mK$, and $t_K$ has degree $mK$.
Thus $\deg F=mK$, and the number of components is given by \eqref{counts}.

\medskip\noindent\textit{Independence.}
For each $s\ge0$, the products $X^\gamma p_j$ with $|\gamma|=s$ and
$1\le j\le K$ are linearly independent. In a relation
$\sum_j f_jp_j=0$ with each $f_j$ homogeneous of degree $s$, the
largest $j$ with $f_j\ne0$ gives the only term of top degree.
Each $T_\delta$ is a nonzero combination of such products with $s=m$,
and different $\delta$ use disjoint sets of products. The $Q_\ell$ are
independent combinations of products with $s=k$. Every term of a
$T_\delta$ has degree divisible by $m$, while every term of a $Q_\ell$
has degree congruent to $k$ modulo $m$. Since $0<k<m$, the two families
are independent of each other.
\end{proof}

\end{document}